\documentclass[11pt,reqno]{amsart}

\usepackage{mathtools,amssymb,bm}
\usepackage{tikz-cd}
\usepackage[a4paper, margin=1in]{geometry}
\usepackage{enumitem}
\usepackage{xcolor}
\usepackage{cite}
\usepackage{hyperref}

\DeclareMathOperator{\id}{id}
\DeclareMathOperator{\tr}{tr}
\DeclareMathOperator{\dom}{dom}

\DeclareMathOperator*{\esssup}{ess\,sup}

\DeclarePairedDelimiter{\abs}{\lvert}{\rvert}
\DeclarePairedDelimiter{\norm}{\lVert}{\rVert}
\DeclarePairedDelimiterX{\inner}[2]{\langle}{\rangle}{#1,#2}

\DeclarePairedDelimiterX{\braket}[2]{\langle}{\rangle}{#1\delimsize\vert#2}
\DeclarePairedDelimiterX{\bracket}[3]{\langle}{\rangle}{#1\delimsize\vert#2\delimsize\vert#3}

\newcommand{\dd}{\mathop{}\!\mathrm{d}}

\theoremstyle{plain}
\newtheorem{thm}{Theorem}[section]

\newtheorem{prop}[thm]{Proposition}
\newtheorem{cor}[thm]{Corollary}

\theoremstyle{definition}

\newtheorem{exmp}[thm]{Example}

\theoremstyle{remark}
\newtheorem{rmk}[thm]{Remark}

\title[Dimension-free vector-valued $L_1$-Poincar\'e inequalities]{Dimension-free vector-valued $\bm{L_1}$-Poincaré inequalities via the semigroup method}

\author{Jinshi Fu}
\address{School of Mathematics and Statistics, Wuhan University,  Wuhan, Hubei 430072, China}
\email{jinshi.fu@whu.edu.cn}

\author{Li Gao}
\address{School of Mathematics and Statistics, Wuhan University,  Wuhan, Hubei 430072, China}
\address{Wuhan Institute of Quantum Technology, Wuhan, Hubei 430072, China }
\email{gao.li@whu.edu.cn}

\begin{document}

\begin{abstract}
    We establish a dimension-free vector-valued $L_1$-Poincar\'e inequality using the semigroup duality method. For symmetric Markov semigroups, we derive a gradient estimate from the directional second moments of weights defined by the kernel and its derivatives. The same moments yield the vector-valued inequality with the gradient measured in the Chevet--Saphar $g_2$-norm. It provides a uniform approach to such inequalities on finite graphs and groups as well as compact manifolds and Lie groups. In particular, this implies an operator-valued inequality for functions taking values in the trace class $S_1^d$, independently of the matrix size. As an application, we obtain dimension-free $L_1$-Poincar\'e inequalities on qubits and quantum tori by the transference principle.
\end{abstract}

\maketitle

\section{Introduction}
Pisier and Maurey \cite[Theorem~2.2]{pisier2006probabilistic} proved a dimension-free Sobolev-type inequality for vector-valued functions on Gaussian spaces. In particular, for a Banach space $X$ and a smooth function $f:\mathbb{R}^n\to X$, one has $$\mathbb E\norm{f(G)-\mathbb Ef(G)}_X \leq (\pi/2)\mathbb E\norm{Df(G)G'}_X$$ where $G$ and $G'$ are independent $n$-dimensional standard Gaussian vectors. For real-valued functions, this yields the sharp Gaussian $L_1$-Poincaré inequality $$\mathbb{E}\abs{f(G)-\mathbb{E}f(G)} \leq \sqrt{\pi/2}\mathbb{E}\abs{\nabla f(G)}.$$ Following Varopoulos' semigroup approach to isoperimetric inequalities \cite{varopoulos1985isoperimetric}, Ledoux recovered this sharp constant through explicit estimates of the Ornstein-Uhlenbeck kernel derivatives \cite[Proposition~8.5 and subsequent discussion]{ledoux1996isoperimetry}. 

This approach yields $L_1$ pseudo-Poincaré inequalities for the heat semigroups on Euclidean space and on Riemannian manifolds with nonnegative Ricci curvature \cite[proof of Proposition~8.1 and Eq.~(8.14)]{ledoux1996isoperimetry}. Analogous estimates for subelliptic diffusions were obtained by Baudoin and Kim under certain curvature conditions \cite[Proposition~2.3]{baudoin2014sobolev} and by Baudoin and Bonnefont on Carnot groups \cite[Eq.~(3.4)]{baudoin2016reverse}. On the Hamming cube, Ivanisvili et al. \cite{ivanisvili2018improving} used this method to recover the dimension-free $L_1$-Poincaré bound $\pi/2$ previously established in \cite{BenEfraim2008,Bakry2014}. For real-valued functions, two recent preprints by Tomar \cite{tomar_2026_24644680} and Han and Wang \cite{han2026fourierpositivitysharppoincare} improved the bound $\pi/2$ to the sharp bound $\sqrt{\pi/2}$.

The semigroup method also yields inequalities for vector-valued functions. Ivanisvili, van Handel, and Volberg \cite{ivanisvili2020rademacher} used it to prove a dimension-free analogue of Pisier's inequality on the Hamming cube, a key ingredient in their resolution of Enflo's longstanding problem of whether Rademacher type and Enflo type coincide. On finite weighted graphs, Gordin \cite[Lemma~2.3]{gordin2025vectorvalued} bounded the $L_p$ deviation from the mean in terms of sums of edge differences with random weights derived from the heat kernel. On the symmetric group, Gordin \cite[Lemma~4.17]{gordin2025vectorvalued} used $p$-th moment bounds for sums of these weights to obtain $L_p$-Poincaré inequalities with the gradient measured in $\ell_p(X)$ for Banach spaces $X$ of Rademacher type $p$.

In this paper, we use this semigroup method to prove a dimension-free $L_1$-Poincaré inequality for Banach-valued functions on products of a probability space $(\Omega,\mu)$ equipped with a symmetric ergodic Markov semigroup. Our main result (Theorem~\ref{prop:banachValuedPoincare}) is 
\begin{align*}
    \norm*{f-\int_{\Omega^n}f\dd\mu^n}_{L_1(\Omega^n;X)}\leq C_2\int_{\Omega^n}g_2(\nabla^{(n)}f)\dd\mu^n.
\end{align*}
Here $\nabla^{(n)}$ denotes the coordinatewise gradient on $\Omega^n$, and $g_2$ is the Chevet--Saphar tensor norm \cite[Section~6.2]{ryan2002tensor}. The coefficient $C_2$ is determined by the directional second moments of the heat kernel weights on $\Omega$ and is independent of both $n$ and the Banach space $X$.

Taking $X = S_1^d$, the space of $d\times d$ matrices equipped with the trace norm, we bound $g_2$ by the matrix column gradient norm. This gives $L_1$-Poincaré inequalities for matrix-valued functions with constants independent of both the number of factors and the matrix size. Applying the transference principle \cite{gao2020fisher,bardet2021group}, we obtain noncommutative $L_1$-Poincaré inequalities for matrices. The same argument also applies to noncommutative tori.

For the quantum depolarizing semigroup on qubits, the heat kernel on the Klein four-group gives the coefficient $2\pi/3$ for the column gradient and $2\sqrt{2}\pi/(3\sqrt{3})$ for the carré du champ gradient. The former was also obtained by Chang and Li \cite[Proposition~2.15]{chang2026quantumtalagrandtypeinequalitiesvariance} by applying semigroup duality directly to matrices, which yields $\sqrt{2/3}\pi$ for the carré du champ \cite[Remark~2.16]{chang2026quantumtalagrandtypeinequalitiesvariance}. The earlier work by Rouzé, Wirth, and Zhang \cite[Theorem~6.14]{rouze2024quantum} obtained coefficients $\pi$ for the column gradient and $\sqrt{2}\pi$ for the carré du champ.

The paper is organized as follows. In Section~\ref{sec:absMarkov}, we develop a framework for $L_1$-Poincaré inequalities in an abstract Markov semigroup setting, prove tensorization and the vector-valued extension, and illustrate the results on finite weighted graphs, finite groups, compact Riemannian manifolds, and compact Lie groups. In Section~\ref{sec:operatorValued}, we compare $g_2$ with the column gradient norm and use transference to obtain noncommutative $L_1$-Poincaré inequalities, first on matrix algebras and then on quantum tori.

\medskip
\noindent\textbf{AI statement.} The main ideas of this work originated with the authors. In finalizing this manuscript, the authors used ChatGPT and Codex to help search the literature, refine the exposition, and explore further implications. The authors take full responsibility for the content of this manuscript.

\medskip
\noindent\textbf{Acknowledgement.} J. Fu and L. Gao are partially supported by the National Natural Science Foundation of China (grant No.~12401163) and the Department of Science and Technology of Hubei Province (Project No.2025EHA041, Project No.2025AFA044). 

\section{The abstract Markov semigroup framework}\label{sec:absMarkov}
In this section, we formulate the semigroup duality method in an abstract Markov semigroup setting, which yields an $L_1$-Poincaré bound expressed in terms of the semigroup kernel and its derivatives. We then show that the associated second-moment bound tensorizes without dimensional loss, and extend the resulting dimension-free inequality to arbitrary vector-valued functions with respect to the Chevet--Saphar $g_2$-norm. Finally, we revisit four classical settings within this framework: finite weighted graphs, finite groups, compact Riemannian manifolds, and compact Lie groups.

\subsection{Semigroup duality and tensorization}\label{subsec:semigroupDuality}
Let $(\Omega,\mu)$ be a probability space, and let $D_1,\ldots,D_m$ be densely defined linear difference or differential operators on $L_2(\Omega)$. We make the following assumptions:
\begin{itemize}
    \item The gradient operator
    \[
        \nabla f=(D_1f,\ldots,D_mf): \dom(\nabla)\longrightarrow L_2(\Omega;\ell_2^m)
    \]
    is densely defined and closed. Then $L\coloneq \nabla^*\nabla$ is nonnegative and self-adjoint \cite[Theorem~V.3.24]{kato1995perturbation}. Hence $P_t\coloneq e^{-tL}$ defines a symmetric semigroup on $L_2(\Omega)$.
    \item For every $t>0$, $P_t\bm{1}=\bm{1}$ and $P_t f \geq 0$ for every nonnegative $f\in  L_2(\Omega)$, so that $P_t$ is a Markov semigroup.
    \item $P_t$ is ergodic: for every $f\in L_2(\Omega)$, $\displaystyle\lim_{t\rightarrow \infty} \norm*{P_t f - \int_\Omega f\dd \mu}_2 = 0$. Equivalently, $\ker\nabla=\mathbb C1$.
\end{itemize}

We further assume that, for each $t>0$, $P_t$ admits a nonnegative measurable kernel $k_t(x,y)$ ($k_t$ is strictly positive almost everywhere since $P_t$ is symmetric and ergodic), so that for $f\in L_\infty(\Omega)$,
\begin{align*}
    P_tf(x)&=\int_\Omega k_t(x,y)f(y)\dd\mu(y).
\end{align*}
Assume also that $D_j^x k_t$ exists for each $j$ and that $D_j$ can be passed under the integral. Define $\xi_{j,t}(x,y)\coloneq D_j^x k_t(x,y)/k_t(x,y)$. Then
\begin{align*}
    D_jP_tf(x)&=\int_\Omega D_j^x k_{t}(x,y)f(y)\dd\mu(y) = \int_\Omega \xi_{j,t}(x,y) f(y)k_t(x,y)\dd \mu(y).
\end{align*}
Applying the identities to $f=1$ gives $\displaystyle\int_\Omega\xi_{j,t}(x,y)k_t(x,y)\dd\mu(y)=0$.

For $p=1,2$, define the following time-dependent coefficient $C_{p,t}$ and its time integral $C_p$ by
\begin{gather*}
    C_{p,t} \coloneq \sup_{\norm{\lambda}_{\ell_2^m} = 1}\esssup_{x\in\Omega}\left(\int_\Omega\abs*{\sum_{j=1}^m\lambda_j\xi_{j,t}(x,y)}^p k_t(x,y)\dd \mu(y)\right)^{1/p},\\
    C_p \coloneq \int_0^\infty C_{p,t} \dd t.
\end{gather*}
By monotonicity of normalized $L_p$-norms, we have $C_{1,t}\leq C_{2,t}$, and thus $C_1\leq C_2$. 

\begin{thm}[$L_1$-Poincaré inequality]\label{thm:abstractL1}
    If $C_1<\infty$, then every $f\in \dom(\nabla)$ satisfies
    \begin{align*}
        \norm*{f-\int_\Omega f\dd \mu}_{L_1(\Omega)} \leq C_1\norm{\nabla f}_{L_1(\Omega;\ell_2^m)}.
    \end{align*}
\end{thm}

\begin{proof}
    For $g\in L_\infty(\Omega)$,
    \begin{align*}
        \abs*{\inner*{f-\int_\Omega f\dd\mu}{g}} = \abs*{\int_0^\infty\inner{\nabla f}{\nabla P_tg}\dd t} \leq \norm{\nabla f}_1\int_0^\infty\norm{\nabla P_t g}_\infty\dd t.
    \end{align*}
    Then it suffices to prove that
    \begin{align*}
        \norm{\nabla P_tg}_{L_\infty(\Omega;\ell_2^m)} \leq C_{1,t}\norm{g}_\infty.
    \end{align*}
    By $\ell_2$ duality and the kernel representation, we obtain
    \begin{align*}
        \norm{\nabla P_tg}_{L_\infty(\Omega;\ell_2^m)} &= \esssup_{x\in\Omega}\sup_{\norm{\lambda}_{\ell_2^m} = 1}\abs*{\sum_{j=1}^m\lambda_jD_jP_tg(x)} = \sup_{\norm{\lambda}_{\ell_2^m} = 1}\norm*{\sum_{j=1}^m\lambda_jD_jP_tg}_{L_\infty(\Omega)}\\
         &= \sup_{\norm{\lambda}_{\ell_2^m} = 1}\norm*{\sum_{j=1}^m\lambda_j\int_\Omega \xi_{j,t}(x,y)g(y)k_t(x,y)\dd \mu(y)}_{L_\infty(\Omega)} \\
        &\leq \norm{g}_\infty\sup_{\norm{\lambda}_{\ell_2^m} = 1}\norm*{\int_\Omega\abs*{\sum_{j=1}^m\lambda_j\xi_{j,t}(x,y)}k_t(x,y)\dd \mu(y)}_{L_\infty(\Omega)}\\
        &= \norm{g}_\infty C_{1,t}.
    \end{align*}
    Integrating in $t$ and taking the supremum over $\norm{g}_\infty\leq1$ gives the claimed bound.
\end{proof}

On the product probability space $(\Omega^n,\mu^{n})$, define the coordinate derivative operators
\begin{align*}
    D_{i,j} \coloneq I^{\otimes (i-1)} \otimes D_{j} \otimes I^{\otimes (n-i)}, \quad 1\leq i\leq n, \quad  1\leq j\leq m.
\end{align*}
Let $\nabla^{(n)}$ be the closure of $(D_{i,j})_{i,j}$, initially defined on $\dom(\nabla)^{\otimes_{\text{alg}}n}$. Denote by $L_i$ the copy of $L$ acting only on the $i$-th coordinate. Define the product generator and the associated semigroup as
\begin{align*}
    L^{(n)}\coloneq (\nabla^{(n)})^* \nabla^{(n)} = \sum_{i=1}^n L_i, \qquad P_t^{(n)} \coloneq e^{-tL^{(n)}} = P_t^{\otimes n}.
\end{align*}
The product semigroup $P_t^{(n)}$ is symmetric, Markov, and ergodic.

For $\bm{x}= (x_1,\cdots , x_n), \bm{y} = (y_1,\cdots,y_n)\in \Omega^n$, the kernel of $P_t^{(n)}$ is given by
\begin{align*}
    k_t^{(n)}(\bm{x},\bm{y}) = \prod_{i=1}^n k_t(x_i,y_i).
\end{align*}
Define $\xi_{i,j,t}^{(n)}(\bm{x},\bm{y})\coloneq \xi_{j,t}(x_i,y_i)$. Then, for $g\in L_\infty(\Omega^n)$,
\begin{align*}
    D_{i,j}P_t^{(n)} g(\bm{x}) = \int_{\Omega^n}\xi_{j,t}(x_i,y_i)g(\bm{y})k_t^{(n)}(\bm{x},\bm{y}) \dd \mu^{n}(\bm{y}).
\end{align*}
For $p=1,2$, let $C_{p,t}^{(n)}$ and $C_p^{(n)}$ denote the corresponding constants for $P_t^{(n)}$.

\begin{thm}[Tensorization]\label{thm:abstractTensorL1}
    For every $t>0$ and $n\geq 1$, we have $C_{2,t}^{(n)} = C_{2,t}$. Moreover, if $C_2<\infty$, then every $f\in \dom(\nabla^{(n)})$ satisfies
    \begin{align*}
        \norm*{f-\int_{\Omega^n}f\dd\mu^n}_{L_1(\Omega^n)} \leq C_2 \norm{\nabla^{(n)} f}_{L_1(\Omega^n;\ell_2^{nm})},
    \end{align*}
    where $C_2$ is independent of $n$.
\end{thm}
\begin{proof}
    Fix $t>0$ and let $(\lambda_{i,j})_{\substack{1\leq i\leq n\\1\leq j\leq m}}$ satisfy $\norm{\lambda}_{\ell_2^{nm}}=1$. Since $\displaystyle\int_\Omega \xi_{j,t}(x,y)k_t(x,y)\dd \mu(y) = 0$, we have
    \begin{align*}
        & \int_{\Omega^n}\abs*{\sum_{\substack{1\leq i\leq n\\1\leq j\leq m}}\lambda_{i,j}\xi_{i,j,t}^{(n)}(\bm{x},\bm{y})}^2 k_t^{(n)}(\bm{x},\bm{y})\dd \mu^{n}(\bm{y})\\
        &= \sum_{i=1}^n\int_{\Omega}\abs*{\sum_{j=1}^m\lambda_{i,j}\xi_{j,t}(x_i,y_i)}^2k_t(x_i,y_i)\dd\mu(y_i)\\
        &\leq \sum_{i=1}^n \left(\sum_{j=1}^m\abs{\lambda_{i,j}}^2\right)C_{2,t}^2 = C_{2,t}^2.
    \end{align*}
    This implies that $C_{2,t}^{(n)} \leq C_{2,t}$. Conversely, by restricting $\lambda$ to the first coordinate ($\lambda_{i,j}=0$ if $i\neq 1$), we obtain $C_{2,t}^{(n)}\geq C_{2,t}$. Thus $C_{2,t}^{(n)} = C_{2,t}$, and integration gives $C_2^{(n)} = C_2$.
    
    If $C_2<\infty$, the Poincaré inequality follows by applying the semigroup duality argument to $P_t^{(n)}$ since $C_1^{(n)}\leq C_2^{(n)} = C_2$.
\end{proof}

\begin{rmk}[Reverse Poincaré inequality]\label{rmk:reversePoincareConstant}
For $t>0$, $C_{2,t}^2$ is the optimal uniform coefficient in the pointwise inequality
\[
    \norm{\nabla P_tg(x)}_{\ell_2^m}^2
    \leq C_{2,t}^2\int_\Omega \abs{g(y)-P_tg(x)}^2k_t(x,y)\dd\mu(y)
    = C_{2,t}^2\bigl(P_t|g|^2(x)-|P_tg(x)|^2\bigr),
\]
for $\mu$-almost every $x$ and all $g\in L_\infty(\Omega)$. Indeed, for $\norm{\lambda}_2=1$,
\[
    \sum_j\lambda_jD_jP_tg(x)
    =\int_\Omega\biggl(\sum_j\lambda_j\xi_{j,t}(x,y)\biggr)
      \bigl(g(y)-P_tg(x)\bigr)k_t(x,y)\dd\mu(y).
\]
Since $\sum_j\lambda_j\xi_{j,t}(x,\cdot)$ is centered, optimality follows by duality in $L_2(k_t(x,\cdot)\mu)$.

Baudoin and Bonnefont \cite[Proposition~2.5]{baudoin2016reverse} used a similar argument based on directional derivatives of the heat kernel to determine the optimal constant on Carnot groups. For the tensorization of reverse Poincaré inequalities on length spaces, see also \cite[Theorem~2.1]{baudoin2026dimension}.
\end{rmk}

\begin{prop}[Finiteness of $C_2$]\label{prop:C2Finiteness}
If $C_2<\infty$, then $L$ has a positive spectral gap $\gamma=\inf(\sigma(L)\setminus\{0\})$ and
\[
    C_2\geq\frac{\pi}{2\sqrt{\gamma}}.
\]
For any $T>0$ such that $b\coloneq\operatorname*{ess\,inf}_{x,y\in\Omega}k_T(x,y)>0$, we have
\[
    \int_0^T C_{2,t}\dd t\leq C_2
    \leq\frac{1}{1-\sqrt{1-b}}\int_0^T C_{2,t}\dd t.
\]
In this case, $C_2<\infty$ if and only if $\int_0^T C_{2,t}\dd t<\infty$.
\end{prop}
\begin{proof}
For $t>0$ with $C_{2,t}<\infty$, integrating the inequality of Remark~\ref{rmk:reversePoincareConstant} in $x$ gives
\[
    \norm{L^{1/2}P_tg}_2^2
    \leq C_{2,t}^2\bigl(\norm{g}_2^2-\norm{P_tg}_2^2\bigr).
\]
Since $L^{1/2}P_t$ is bounded on $L_2(\Omega)$, this holds for all $g\in L_2(\Omega)$ by density. The spectral theorem gives $\lambda e^{-2\lambda t}\leq C_{2,t}^2(1-e^{-2\lambda t})$ for every $\lambda\in\sigma(L)\setminus\{0\}$. Integrating in $t$ and substituting $r=e^{-\lambda t}$, we obtain
\begin{align*}
    C_2\geq\sqrt{\lambda}\int_0^\infty\frac{e^{-\lambda t}}{\sqrt{1-e^{-2\lambda t}}}\dd t = \frac{1}{\sqrt{\lambda}}\int_0^1\frac{\dd r}{\sqrt{1-r^2}}
    =\frac{\pi}{2\sqrt{\lambda}},
\end{align*}
so $\gamma\geq\pi^2/(4C_2^2)>0$ whenever $C_2<\infty$.

For the upper bound, set $R=P_T-b\mathbb E$. Its kernel $k_T(x,y)-b$ is nonnegative and has mass $1-b$, so Cauchy--Schwarz gives $\abs{Rh}^2\leq(1-b)R|h|^2$. Since $\nabla$ annihilates constants, Remark~\ref{rmk:reversePoincareConstant} yields, for $g\in L_\infty(\Omega)$ and $c\in\mathbb C$,
\begin{align*}
    \norm{\nabla P_{t+T}g}_{\ell_2^m}^2
    =\norm{\nabla P_tR(g-c)}_{\ell_2^m}^2\leq C_{2,t}^2 P_t|R(g-c)|^2
    \leq (1-b)C_{2,t}^2 P_{t+T}|g-c|^2.
\end{align*}
The pointwise minimum over $c$ is attained at $c=P_{t+T}g(x)$ and yields the variance $P_{t+T}|g|^2(x)-|P_{t+T}g(x)|^2$. By optimality in Remark~\ref{rmk:reversePoincareConstant}, $C_{2,t+T}\leq\sqrt{1-b}\,C_{2,t}$. Iterating and integrating gives
\[
    C_2=\sum_{j=0}^\infty\int_0^T C_{2,t+jT}\dd t
    \leq\sum_{j=0}^\infty(1-b)^{j/2}\int_0^T C_{2,t}\dd t
    =\frac{1}{1-\sqrt{1-b}}\int_0^T C_{2,t}\dd t.\qedhere
\]
\end{proof}

\subsection{Vector-valued Poincaré inequalities}\label{subsec:banachValued}
Let $X$ be a Banach space. For the algebraic tensor product $\ell_2^m\otimes X$, the Chevet--Saphar norm $g_2$ \cite[Section~6.2]{ryan2002tensor} is defined by
\begin{align*}
    g_2(u)=\inf_{u = \sum_r a_r\otimes x_r}\norm{(a_r)}_{\ell_2(\ell_2^m)}\norm{(x_r)_r}_{\ell_2^w(X)},
\end{align*}
where $\norm{(x_r)_r}_{\ell_2^w(X)} = \sup_{\norm{x^*}_{X^*}\leq1} \left(\sum_r\abs{x^*(x_r)}^2\right)^{1/2}$ is the weak $\ell_2$ norm. For $u=\sum_{j=1}^m e_j\otimes x_j$, $g_2(u)$ equals the absolutely $2$-summing norm of the operator $T_u:\ell_2^m\to X$ defined by $T_ue_j=x_j$ \cite[Section~6.3]{ryan2002tensor}. In particular, if $X$ is a Hilbert space, then $g_2$ coincides with the Hilbert--Schmidt norm.

We denote by $\nabla^{(n)}$ the closure of $\nabla^{(n)}\otimes I_X$ on $L_2(\Omega^n;X)$, taking values in $L_2(\Omega^n;\ell_2^{nm}\otimes X)$.

\begin{thm}[Banach-valued $L_1$-Poincaré inequality]\label{prop:banachValuedPoincare}
Let $X$ be a Banach space and $n\geq 1$. If $C_2<\infty$, then every function $f:\Omega^n\to X$ in $\dom(\nabla^{(n)})$ satisfies
\begin{align}
    \norm*{f-\int_{\Omega^n}f\dd\mu^n}_{L_1(\Omega^n;X)} \leq C_2\int_{\Omega^n}g_2(\nabla^{(n)}f)\dd\mu^n. \label{eq:banachG2Poincare}
\end{align}
\end{thm}
\begin{proof}
Applying the semigroup duality argument with $g\in L_\infty(\Omega^n;X^*)$ and $\norm{g}_\infty\leq1$, we obtain
\begin{align*}
    &\norm*{f-\int_{\Omega^n}f\dd\mu^n}_{L_1(\Omega^n;X)}
    =\sup_g\abs*{-\int_0^\infty\frac{\dd}{\dd t}
      \int_{\Omega^n}\inner*{P_t^{(n)}f}{g}\dd\mu^n\dd t}\\
    &\quad=\sup_g\abs*{\int_0^\infty\iint_{\Omega^n\times\Omega^n}
      \inner*{\sum_{i,j}\overline{\xi_{i,j,t}^{(n)}(\bm x,\bm y)}D_{i,j}f(\bm x)}{g(\bm y)}
      k_t^{(n)}(\bm x,\bm y)\dd\mu^n(\bm y)\dd\mu^n(\bm x)\dd t}\\
    &\quad\leq\int_0^\infty\iint_{\Omega^n\times\Omega^n}
      \norm*{\sum_{i,j}\overline{\xi_{i,j,t}^{(n)}(\bm x,\bm y)}D_{i,j}f(\bm x)}_X
      k_t^{(n)}(\bm x,\bm y)\dd\mu^n(\bm y)\dd\mu^n(\bm x)\dd t.
\end{align*}
For the edge gradient on finite weighted graphs, this estimate coincides with Gordin's inequality for $p=1$ \cite[Lemma~2.3]{gordin2025vectorvalued}.

Fix $t>0$ and write $\dd\nu_{\bm x,t}(\bm y)=k_t^{(n)}(\bm x,\bm y)\dd\mu^n(\bm y)$ and $\xi_t^{(n)}=(\xi_{i,j,t}^{(n)}(\bm x,\bm y))_{i,j}$. Since $C_{2,t}^{(n)}=C_{2,t}$ by Theorem~\ref{thm:abstractTensorL1}, we have $\int_{\Omega^n}\abs{(\xi_t^{(n)})^*a}^2\dd\nu_{\bm x,t}\leq C_{2,t}^2\norm{a}_2^2$ for $\mu^n$-almost every $\bm x$ and all $a\in\ell_2^{nm}$. For any decomposition $\nabla^{(n)}f(\bm x)=\sum_r a_r\otimes x_r$, duality, Cauchy--Schwarz, and the definition of the weak $\ell_2$ norm give
\begin{align*}
    &\int_{\Omega^n}\norm*{\sum_{i,j}\overline{\xi_{i,j,t}^{(n)}}D_{i,j}f(\bm x)}_X\dd\nu_{\bm x,t}
    =\int_{\Omega^n}\norm*{\sum_r\bigl((\xi_t^{(n)})^*a_r\bigr)x_r}_X\dd\nu_{\bm x,t}\\
    &\quad=\int_{\Omega^n}\sup_{\norm{x^*}_{X^*}\leq1}
      \abs*{\sum_r\bigl((\xi_t^{(n)})^*a_r\bigr)x^*(x_r)}\dd\nu_{\bm x,t}
    \leq\int_{\Omega^n}\left(\sum_r\abs{(\xi_t^{(n)})^*a_r}^2\right)^{1/2}\dd\nu_{\bm x,t}\,
      \norm{(x_r)_r}_{\ell_2^w(X)}\\
    &\quad\leq\left(\sum_r\int_{\Omega^n}\abs{(\xi_t^{(n)})^*a_r}^2\dd\nu_{\bm x,t}\right)^{1/2}
      \norm{(x_r)_r}_{\ell_2^w(X)}
    \leq C_{2,t}\norm{(a_r)_r}_{\ell_2(\ell_2^{nm})}\norm{(x_r)_r}_{\ell_2^w(X)}.
\end{align*}
Taking the infimum over all decompositions bounds the integral in $\bm y$ by $C_{2,t}g_2(\nabla^{(n)}f(\bm x))$. Integrating in $\bm x$ and $t$ gives Eq.~\eqref{eq:banachG2Poincare}.
\end{proof}

For the standard Ornstein--Uhlenbeck semigroup, Mehler's formula gives $C_{2,t}=(e^{2t}-1)^{-1/2}$ and hence $C_2=\pi/2$. For Hilbert-valued functions on $\mathbb R^n$, Theorem~\ref{prop:banachValuedPoincare} thus recovers the Gaussian $L_1$-Poincaré inequality in \cite[Theorem~2.7 with $q=1$]{addona2022equivalence}.

\subsection{Examples}\label{subsec:discreteContinuousExamples}
The following examples illustrate how the coefficient $C_2$ in Eq.~\eqref{eq:banachG2Poincare} depends on the underlying space.

\subsubsection{Finite weighted graphs}\label{subsec:finiteWeightedGraphs}
Let $V$ be the vertex set of a finite graph with uniform probability measure $\mu$ and symmetric weights $w_{xz}\geq0$. Assume that $w_{xx}=0$ and that the edges of positive weight connect $V$. Set
\[
    Lf(x)=\sum_{z\in V}w_{xz}(f(x)-f(z)),\qquad
    D_z f(x)=\sqrt{\frac{w_{xz}}2}\,(f(x)-f(z)).
\]
Then $L=\nabla^*\nabla$ for $\nabla=(D_z)_{z\in V}$. The heat semigroup $P_t=e^{-tL}$ has kernel $k_t(x,y)=|V|(P_t\bm1_{\{y\}})(x)$ with respect to $\mu$, and
\[
    \xi_{z,t}(x,y)=\sqrt{\frac{w_{xz}}2}\,
    \frac{k_t(x,y)-k_t(z,y)}{k_t(x,y)}.
\]
Random weights similar to $\xi_{z,t}$ appear in the works of Gordin \cite[Eq.~(10) and Lemma~2.1]{gordin2025vectorvalued} and Han and Wang \cite[Proposition~3.1]{han2026fourierpositivitysharppoincare}.

To prove that $C_2(V)$ is finite, let $d>0$ be an upper bound for the weighted degrees $\sum_z w_{xz}$. Taking $K=-d$ in \cite[Corollary~3.8 and Theorem~3.20(iii)]{liu2019curvature} gives the reverse Poincaré inequality
\begin{equation}\label{eq:graphReversePoincare}
    \abs{\nabla P_tf}^2\leq\frac{d}{1-e^{-2dt}}\bigl(P_t|f|^2-|P_tf|^2\bigr),\qquad t>0.
\end{equation}
By Remark~\ref{rmk:reversePoincareConstant}, $C_{2,t}(V)^2\leq d/(1-e^{-2dt})$. Gordin \cite[Lemma~4.9]{gordin2025vectorvalued} obtained a similar bound for $C_{2,t}$ on finite Cayley graphs. Since $C_{2,t}(V)=O(t^{-1/2})$ as $t\downarrow0$ and $\min_{x,y}k_1(x,y)>0$, Proposition~\ref{prop:C2Finiteness} gives $C_2(V)<\infty$.

\begin{prop}[Dependence of $C_2$ on graph size]\label{prop:graphKernelGrowth}
For a connected simple graph with unit edge weights, $N=|V|\geq2$, maximum degree at most $d$ and spectral gap $\gamma>0$, the kernel coefficient satisfies
\begin{equation}\label{eq:graphKernelDistanceLower}
    \frac{\sqrt2}{dN^2}\sum_{x,y\in V}\operatorname{dist}(x,y)
    \leq C_2(V)\leq\frac{4\sqrt d}{\gamma}\log(2N).
\end{equation}
In particular, for a family of $d$-regular expanders with fixed $d\geq3$ and spectral gaps at least $\gamma_0>0$, we have
\begin{equation}\label{eq:expanderKernelGrowth}
    \log N\lesssim_d C_2(V)\lesssim_{d,\gamma_0}\log N
    \qquad\text{as }N\to\infty.
\end{equation}
\end{prop}

\begin{proof}
For the lower bound, consider the Fréchet embedding \cite[Proposition~15.6.1]{matousek2002lectures}
\[
    F:V\longrightarrow\ell_\infty(V),\qquad F(x)=(\operatorname{dist}(x,z))_{z\in V}.
\]
Taking the $x$-th coordinate and using $\operatorname{dist}(x,x)=0$ gives $\norm{F(x)-\mathbb EF}_\infty\geq N^{-1}\sum_y\operatorname{dist}(x,y)$. For $z\sim x$, we have
\[
    \norm{D_zF(x)}_\infty
    =\frac1{\sqrt2}\max_{y\in V}\abs{\operatorname{dist}(x,y)-\operatorname{dist}(z,y)}
    \leq\frac{\operatorname{dist}(x,z)}{\sqrt2}
    =\frac1{\sqrt2}.
\]
Using the decomposition $\nabla F(x)=\sum_{z\sim x}e_z\otimes D_zF(x)$ in the definition of $g_2$, we obtain
\[
    g_2(\nabla F(x))\leq\sqrt{\deg(x)}
    \left(\sum_{z\sim x}\norm{D_zF(x)}_\infty^2\right)^{1/2}
    \leq\frac d{\sqrt2}.
\]
Averaging in $x$ and using Eq.~\eqref{eq:banachG2Poincare} gives the lower bound in Eq.~\eqref{eq:graphKernelDistanceLower}.

For the upper bound, we first estimate $\min_{x,y\in V}k_T(x,y)$ in order to apply Proposition~\ref{prop:C2Finiteness}. For $T=2\log N/\gamma$, the Cauchy--Schwarz inequality and the spectral gap estimate give
\[
    \abs{k_T(x,y)-1}
    =\abs*{\inner{N\bm1_{\{x\}}-1}{P_T(N\bm1_{\{y\}}-1)}}
    \leq(N-1)e^{-\gamma T}=\frac{N-1}{N^2}\leq\frac14.
\]
Thus $b\geq3/4$ in Proposition~\ref{prop:C2Finiteness}. Using the bound on $C_{2,t}$ following Eq.~\eqref{eq:graphReversePoincare}, we obtain
\begin{align*}
    C_2(V)&\leq2\int_0^T\sqrt{\frac{d}{1-e^{-2dt}}}\dd t
    =\frac2{\sqrt d}\log\left(e^{dT}+\sqrt{e^{2dT}-1}\right)\\
    &\leq\frac2{\sqrt d}\log(2e^{dT})
    =2\sqrt d\,T+\frac{2\log2}{\sqrt d}\leq\frac{4\sqrt d}{\gamma}\log(2N),
\end{align*}
where we used $\gamma\leq\norm{L}_{2\to2}\leq2d$ in the last step, since
\[
    \inner{Lf}{f}
    =\frac1{2N}\sum_{x\in V}\sum_{z\sim x}\abs{f(x)-f(z)}^2
    \leq\frac2N\sum_{x\in V}\deg(x)\abs{f(x)}^2
    \leq2d\norm{f}_2^2.
\]

For the expander family, a ball of radius $r$ contains at most $1+d\sum_{j=0}^{r-1}(d-1)^j$ vertices (see \cite[proof of Theorem~15.5.1]{matousek2002lectures}). For $r=\lfloor\log N/(2\log(d-1))\rfloor$ this is $O_d(\sqrt N)$, so for large $N$ at least half the vertices lie farther than $r$ from each $x$. The average distance is therefore at least $r/2$. Substituting this bound and $\gamma\geq\gamma_0$ into Eq.~\eqref{eq:graphKernelDistanceLower} gives Eq.~\eqref{eq:expanderKernelGrowth}.
\end{proof}

For this expander family, the Fréchet embedding above gives a lower bound of order $\log N$ for any $L_1$-Poincaré constant on $V$ with the $g_2$-gradient norm that is valid for all Banach spaces $X$ (cf.~\cite[Proposition~6.4]{eskenazis2022average}). Proposition~\ref{prop:graphKernelGrowth} shows that $C_2(V)$ is of order $\log N$. For real-valued functions on $V$, Cheeger's inequality \cite[Theorem~4.11]{hoory2006expanders} yields an $L_1$-Poincaré bound independent of $N$.

\subsubsection{Finite groups}\label{subsec:finiteGroups}
Let $G$ be a finite group with normalized counting measure $\mu$ and let $S=S^{-1}$ be a generating set. Consider the random walk on the Cayley graph $\operatorname{Cay}(G,S)$ that moves from $x$ to $xs$ with probability $1/|S|$ for each $s\in S$ \cite[Section~2.6]{levin2017markov}. Write $R_sf(x)=f(xs)$ and $D_s=I-R_s$. Since $R_s^*=R_{s^{-1}}$, the normalized edge gradient and the generator satisfy
\[
    \nabla_S f\coloneq\frac1{\sqrt{2|S|}}(D_sf)_{s\in S},\qquad
    L_S=I-\frac1{|S|}\sum_{s\in S}R_s=\nabla_S^*\nabla_S.
\]
This is the weighted graph above with $w_{x,xs}=1/|S|$ for $s\in S\setminus\{e\}$. By left invariance, $k_t(x,y)=k_t(e,x^{-1}y)$. Writing $k_t(y)=k_t(e,y)$, we obtain
\[
    P_tf(x)=\mathbb E_y[k_t(y)f(xy)],\qquad
    D_sP_tf(x)=\mathbb E_y[k_t(y)\xi_{s,t}(y)f(xy)],
\]
where $\xi_{s,t}(y)=1-k_t(s^{-1}y)/k_t(y)$ is the weight for the difference $D_s$.

To compute $C_{2,t}$, we first write the directional second moment as a quadratic form in $\lambda=(\lambda_s)_{s\in S}$,
\[
    \mathbb E_y\left[k_t(y)\abs*{\sum_{s\in S}\lambda_s\xi_{s,t}(y)}^2\right]
    =\lambda^*M_t\lambda,\qquad
    M_t=\left(\mathbb E_y[k_t(y)\xi_{s,t}(y)\xi_{r,t}(y)]\right)_{s,r\in S}.
\]
The supremum over $\norm{\lambda}_2=1$ is the largest eigenvalue of the covariance matrix $M_t$. Thus for the normalized edge gradient $\nabla_S$, $C_{2,t}^2=\norm{M_t}_\infty/(2|S|)$ and the coefficient in Eq.~\eqref{eq:banachG2Poincare} is
\begin{equation}\label{eq:groupEdgeCoefficient}
    C_2(G,S)\coloneq\int_0^\infty C_{2,t}\dd t
    =\frac1{\sqrt{2|S|}}\int_0^\infty\norm{M_t}_\infty^{1/2}\dd t.
\end{equation}

We now compute $C_2$ explicitly for two different gradients associated with the same semigroup.

\begin{exmp}[Two gradients for the classical depolarizing semigroup]\label{exmp:fourPointAveraging}
Let $G$ be a finite group of order $N\geq2$ and take $S=G$ as the generating set. We consider the classical depolarizing semigroup with generator $L_S=I-E$, where $Ef=(\mathbb Ef)\bm1$. Then
\[
    P_t=E+e^{-t}(I-E),\qquad
    k_t(y)=1+e^{-t}\bigl(N\bm1_{\{y=e\}}-1\bigr).
\]
The averaging gradient and the edge gradient are given respectively by
\[
    \mathfrak D=\frac1N\sum_{s\in G}D_s=I-E,\qquad
    \nabla_S=\frac1{\sqrt{2N}}(D_s)_{s\in G}.
\]
Both satisfy $\mathfrak D^*\mathfrak D=L_S=\nabla_S^*\nabla_S$. For scalar-valued $f$, these two gradients satisfy
\[
    \abs{\nabla_S f(x)}^2
    =\frac12\left(\abs{\mathfrak D f(x)}^2+\mathbb E\abs{\mathfrak D f}^2\right).
\]
Thus the two gradients have equal $L_2$-norms, although their $L_1$-norms may differ.

\smallskip
\noindent\textbf{Averaging gradient.} Since $\mathfrak D k_t=k_t-1$, we have $(C_{2,t}^{\mathrm{avg}})^2=\mathbb E_y[|k_t(y)-1|^2/k_t(y)]$. Hence
\[
    C_2^{\mathrm{avg}}
    =\int_0^\infty\frac{\sqrt{N-1}\,e^{-t}}{\sqrt{(1+(N-1)e^{-t})(1-e^{-t})}}\dd t
    =2\arctan\sqrt{N-1}.
\]

\smallskip
\noindent\textbf{Edge gradient.} For $s\in G$, we have $\xi_{s,t}(y)=Ne^{-t}(\bm1_{\{y=e\}}-\bm1_{\{y=s\}})/k_t(y)$. Since $\xi_{e,t}\equiv0$, the row and column of $M_t$ indexed by $e$ are zero. For $s,r\ne e$, we have
\[
    (M_t)_{s,r}=\mathbb E_y[k_t(y)\xi_{s,t}(y)\xi_{r,t}(y)]
    =Ne^{-2t}\left(\frac{\delta_{sr}}{k_t(s)}+\frac1{k_t(e)}\right).
\]
Writing $\mathbf1$ for the all-ones vector in $\mathbb R^{N-1}$ and using $\norm{\mathbf1\cdot\mathbf1^{\mathsf T}}_\infty=N-1$, we obtain
\begin{align*}
    M_t&=0\oplus Ne^{-2t}\left(\frac{I}{1-e^{-t}}
                +\frac{\mathbf1\cdot\mathbf1^{\mathsf T}}{1+(N-1)e^{-t}}\right),\\
    \norm{M_t}_\infty
    &=Ne^{-2t}\left(\frac1{1-e^{-t}}+\frac{N-1}{1+(N-1)e^{-t}}\right)
      =\frac{N^2e^{-2t}}{(1+(N-1)e^{-t})(1-e^{-t})}.
\end{align*}
By Eq.~\eqref{eq:groupEdgeCoefficient},
\[
    C_2^{\mathrm{edge}}=\frac1{\sqrt{2N}}\int_0^\infty
    \frac{Ne^{-t}}{\sqrt{(1+(N-1)e^{-t})(1-e^{-t})}}\dd t
    =\sqrt{\frac{2N}{N-1}}\arctan\sqrt{N-1}.
\]

In particular, the Klein four-group $G=\mathbb Z_2\times\mathbb Z_2$ gives $2\pi/3$ for $\mathfrak D$ and $2\sqrt2\pi/(3\sqrt3)$ for $\nabla_S$. The same integral for $\mathfrak D$ occurs in the qubit estimate of Chang and Li \cite[proof of Proposition~2.15]{chang2026quantumtalagrandtypeinequalitiesvariance}.
\end{exmp}

\subsubsection{Compact Riemannian manifolds}\label{subsec:compactRiemannian}
Let $(M,g)$ be a compact connected Riemannian manifold of positive dimension without boundary, with normalized volume $\mu$.

\medskip

\noindent\textbf{Riemannian gradient.} Let $\nabla$ denote the gradient with respect to $g$ and $L=\nabla^*\nabla=-\Delta_g$ the nonnegative Laplace--Beltrami operator. The heat semigroup $P_t=e^{-tL}$ is symmetric and ergodic \cite[Chapter~VI, Section~1]{chavel1984eigenvalues} with a smooth strictly positive kernel $k_t$ \cite[Theorem~4.1.4]{hsu2002stochastic}. In a local orthonormal frame, the weights $\xi_{j,t}$ are the components of $\nabla_x\log k_t(x,y)$. Both $C_{2,t}(M)$ and $g_2(\nabla^{(n)}f)$ are independent of the choice of orthonormal frame.

By compactness, $\operatorname{Ric}\geq\rho g$ for some $\rho\in\mathbb R$. The reverse Poincaré inequality of Bakry, Gentil and Ledoux \cite[Theorem~4.7.2(iv)]{Bakry2014} and Remark~\ref{rmk:reversePoincareConstant} give
\begin{equation}\label{eq:ricciC2Bound}
    C_{2,t}(M)^2\leq\frac{\rho}{e^{2\rho t}-1},
\end{equation}
where the right-hand side is understood as $1/(2t)$ when $\rho=0$. Hence $C_{2,t}(M)=O(t^{-1/2})$ as $t\downarrow0$. Since $\min_{x,y\in M}k_1(x,y)>0$, Proposition~\ref{prop:C2Finiteness} gives $C_2(M)<\infty$. If $\rho>0$, integrating the square root of Eq.~\eqref{eq:ricciC2Bound} gives $C_2(M)\leq\pi/(2\sqrt\rho)$.

\medskip

\noindent\textbf{Horizontal gradient.} Let $Y_1,\ldots,Y_m$ be a Hörmander system of smooth real vector fields on $M$, so that the fields and their iterated Lie brackets span $T_xM$ at every $x\in M$. The horizontal gradient and the corresponding sub-Laplacian are
\[
    \nabla_{\mathcal H}f=(Y_1f,\ldots,Y_mf),\qquad
    L_{\mathcal H}=\nabla_{\mathcal H}^*\nabla_{\mathcal H}=\sum_{j=1}^m Y_j^*Y_j.
\]
The heat semigroup $P_t^{\mathcal H}=e^{-tL_{\mathcal H}}$ also has a smooth strictly positive kernel \cite[Section~7.2]{baudoinyang2026liyau}.

Let $\gamma$ be the first positive eigenvalue of $L_{\mathcal H}$. Combining the reverse Poincaré inequality of Baudoin and Yang \cite[Lemma~4.2 and Theorem~7.6(b)]{baudoinyang2026liyau} with Remark~\ref{rmk:reversePoincareConstant}, we obtain
\[
    \bigl(C_{2,t}^{\mathcal H}\bigr)^2\leq\frac{A^2\gamma}{e^{2\gamma t}-1},
\]
where $A$ is a constant depending on $L_{\mathcal H}$. The square root of this bound is integrable on $(0,\infty)$, giving $C_2^{\mathcal H}\leq A\pi/(2\sqrt\gamma)$. Proposition~\ref{prop:C2Finiteness} also gives $C_2^{\mathcal H}\geq\pi/(2\sqrt\gamma)$.

\subsubsection{Compact Lie groups}\label{subsec:compactLieGroups}
Let $G$ be a compact connected Lie group with a bi-invariant Riemannian metric and normalized Haar measure $\mu$. Let $\mathcal H=\{Y_1,\ldots,Y_m\}$ be an orthonormal family generating the Lie algebra $\mathfrak g$ under Lie brackets. The corresponding left-invariant vector fields form a Hörmander system on $G$ \cite[Section~7.5]{baudoinyang2026liyau}. Since $Y_j^*=-Y_j$, the horizontal gradient and the sub-Laplacian are
\[
    \nabla_{\mathcal H}=(Y_1,\ldots,Y_m),\qquad
    L_{\mathcal H}=-\sum_{j=1}^m Y_j^2.
\]
When $\mathcal H$ is an orthonormal basis of $\mathfrak g$, we recover the Riemannian gradient and the nonnegative Laplace--Beltrami operator.

\begin{exmp}[$\mathrm{SU}(2)$]\label{exmp:SU2}
Equip $G=\mathrm{SU}(2)$ with the bi-invariant metric induced by $\inner{A}{B}=-\frac12\tr(AB)$ on $\mathfrak{su}(2)$. The matrices
\[
    X=-i\begin{pmatrix}0&1\\1&0\end{pmatrix},
    \qquad
    Y=-i\begin{pmatrix}0&-i\\i&0\end{pmatrix},
    \qquad
    Z=-i\begin{pmatrix}1&0\\0&-1\end{pmatrix}
\]
form an orthonormal basis of $\mathfrak{su}(2)$. The set $\mathcal H=\{X,Y\}$ generates $\mathfrak{su}(2)$ since $[X,Y]=2Z$. The full Laplacian and sub-Laplacian, with their associated gradients, are
\[
    L=-(X^2+Y^2+Z^2),
    \quad \nabla=(X,Y,Z),
    \qquad
    L_{\mathcal H}=-(X^2+Y^2),
    \quad \nabla_{\mathcal H}=(X,Y).
\]
Baudoin and Bonnefont \cite[Section~4.3]{baudoin2009su2heat} identify the optimal coefficient $C(t)$ in the horizontal reverse Poincaré inequality. By Remark~\ref{rmk:reversePoincareConstant}, $C(t)=(C_{2,t}^{\mathcal H})^2$ in our notation.

The heat kernel expansions in \cite[Section~3]{baudoin2009su2heat} show that the spectral gaps of $L$ and $L_{\mathcal H}$ are $3$ and $2$, respectively. With the chosen metric, $G$ is isometric to the unit round three-sphere, so $\operatorname{Ric}=2g$. Combining the lower bound in Proposition~\ref{prop:C2Finiteness} with the Ricci curvature estimate in Eq.~\eqref{eq:ricciC2Bound}, we obtain
\[
    \frac{\pi}{2\sqrt3}\leq C_2(\mathrm{SU}(2))\leq\frac{\pi}{2\sqrt2},
    \qquad C_2^{\mathcal H}\geq\frac{\pi}{2\sqrt2}.
\]
For comparison, the optimal $L_1$-Poincaré constant for real-valued functions on $\mathrm{SU}(2)^n$ with the full gradient is $\pi/4$, independently of $n$ \cite{cianchi1989sharp,barthe2000isoperimetry}.

\end{exmp}

\begin{exmp}[Tori]\label{exmp:flatTori}
Let $\mathbb T=\mathbb R/2\pi\mathbb Z$ and equip $\mathbb T^d$ with the standard flat metric. By Theorem~\ref{thm:abstractTensorL1}, $C_2(\mathbb T^d)=C_2(\mathbb T)$. The heat kernel on $\mathbb T$ with respect to normalized Haar measure is $k_t(x)=\sum_{\ell\in\mathbb Z}e^{-\ell^2t}e^{i\ell x}$. The Fisher information formula of Jang et al.~\cite[Lemma~A.2]{jang2026wrappednormal} with $q=e^{-t}$ gives
\[
    C_{2,t}(\mathbb T)^2
    =\frac1{2\pi}\int_{-\pi}^{\pi}\frac{\abs{k_t'(x)}^2}{k_t(x)}\dd x
    =\sum_{\ell=1}^\infty(-1)^{\ell+1}\frac{\ell e^{-\ell^2t}}{\sinh(\ell t)}
    \leq\frac{2}{e^{2t}-1}.
\]
The alternating sum is bounded by its first term since $\ell/\sinh(\ell t)$ decreases in $\ell$. As the circle has zero Ricci curvature, Eq.~\eqref{eq:ricciC2Bound} also gives $C_{2,t}(\mathbb T)^2\leq 1/(2t)$. Thus
\[
    C_2(\mathbb T)
    \leq\int_0^{\log 2}\frac{\dd t}{\sqrt{2t}}
    +\int_{\log 2}^\infty\sqrt{\frac{2}{e^{2t}-1}}\dd t
    =\sqrt{2\log 2}+\frac{\pi}{3\sqrt2}<1.918.
\]
For comparison, the optimal $L_1$-Poincaré constant for real-valued functions on $\mathbb{T}^d$ is $\pi/2$, independently of $d$ (cf.~\cite[Theorem~1.2]{milman2026spectral}).
\end{exmp}

\section{Noncommutative \texorpdfstring{$L_1$}{L1}-Poincaré inequalities via transference}\label{sec:operatorValued}
In this section, we apply Theorem~\ref{prop:banachValuedPoincare} to functions taking values in noncommutative $L_1$ spaces. By comparing the Chevet--Saphar $g_2$-norm with the column gradient norm, we obtain an operator-valued $L_1$-Poincaré inequality with the same dimension-free coefficient $C_2$. We then use transference through trace-preserving group actions to derive noncommutative $L_1$-Poincaré inequalities on matrix algebras and quantum tori.

\subsection{Comparison of \texorpdfstring{$g_2$}{g2} with the column norm}
Let $\mathcal M$ be a von Neumann algebra with a faithful normal finite trace $\tau$. We write $L_p(\mathcal M)=L_p(\mathcal M,\tau)$ and take $\tau=\tr$ when $\mathcal M=M_d$.

\begin{prop}[Column norm comparison]\label{prop:columnNormComparison}
For $A_1,\ldots,A_m\in L_1(\mathcal M)$, we have
\[
    g_2\left(\sum_{j=1}^m e_j\otimes A_j\right)
    \leq \norm*{\left(\sum_{j=1}^m A_j^*A_j\right)^{1/2}}_1.
\]
\end{prop}
\begin{proof}
Consider the polar decomposition of the column
\[
    A=\begin{pmatrix} A_1\\ \vdots\\ A_m \end{pmatrix}
    =\begin{pmatrix} U_1\\ \vdots\\ U_m \end{pmatrix}B,
    \qquad B
    =\left[\begin{pmatrix} A_1^*&\cdots&A_m^* \end{pmatrix}
      \begin{pmatrix} A_1\\ \vdots\\ A_m \end{pmatrix}\right]^{1/2}
    =\left(\sum_j A_j^*A_j\right)^{1/2}.
\]
The column $U=(U_1,\ldots,U_m)^{\mathsf T}$ is a partial isometry. We write $A_j=(U_jB^{1/2})B^{1/2}$, where both factors belong to $L_2(\mathcal M)$ since $B=\abs{A}\in L_1(\mathcal M)$. Applying the metric mapping property of tensor norms to right multiplication by $B^{1/2}$ and recalling that $g_2$ coincides with the Hilbert--Schmidt norm on $\ell_2^m\otimes L_2(\mathcal M)$, we obtain
\begin{align*}
    g_2^{L_1(\mathcal M)}\left(\sum_j e_j\otimes A_j\right)
    &\leq \norm{B^{1/2}}_2\,g_2^{L_2(\mathcal M)}\left(\sum_j e_j\otimes U_jB^{1/2}\right)\\
    &=\norm{B^{1/2}}_2\left(\sum_j\norm{U_jB^{1/2}}_2^2\right)^{1/2}
      =\norm{B^{1/2}}_2\,\tau\left(B^{1/2}U^*UB^{1/2}\right)^{1/2}.
\end{align*}
Since $U^*U=\sum_j U_j^*U_j$ is the support projection of $B$, we have $U^*UB^{1/2}=B^{1/2}$. Hence
\[
    g_2\left(\sum_j e_j\otimes A_j\right)
    \leq\norm{B^{1/2}}_2\tau(B)^{1/2}
    =\norm{B}_1
    =\norm*{\left(\sum_{j=1}^m A_j^*A_j\right)^{1/2}}_1.\qedhere
\]
\end{proof}

For $f:\Omega^n\to L_1(\mathcal M)$ in $\dom(\nabla^{(n)})$, write $\abs{\nabla^{(n)}f}=(\sum_{i,j}\abs{D_{i,j}f}^2)^{1/2}$.
By Proposition~\ref{prop:columnNormComparison}, $g_2(\nabla^{(n)}f)\leq\norm{\abs{\nabla^{(n)}f}}_1$. Taking $X=L_1(\mathcal M)$ in Theorem~\ref{prop:banachValuedPoincare} gives the following result.

\begin{cor}[$L_1$-Poincaré inequality for the column gradient]\label{cor:operatorValuedL1}
Under the assumptions of Theorem~\ref{prop:banachValuedPoincare}, every $f:\Omega^n\to L_1(\mathcal M)$ in $\dom(\nabla^{(n)})$ satisfies
\[
    \norm*{f-\int_{\Omega^n}f\dd\mu^n}_{L_1(\Omega^n;L_1(\mathcal M))}
    \leq C_2\int_{\Omega^n}\norm*{\abs{\nabla^{(n)}f}}_{L_1(\mathcal M)}\dd\mu^n.
\]
\end{cor}

For $\mathcal M=M_d$, the constant $C_2$ is independent of both $n$ and $d$. In particular, the same bound holds for functions taking values in $M_d^{\otimes n}\cong M_{d^n}$.

\subsection{Transference via compact group actions}\label{subsec:transference}
We recall the transference principle for compact groups \cite{gao2020fisher,bardet2021group}. Let $G$ be a compact group with normalized Haar measure $\mu$, acting on $(\mathcal M,\tau)$ by trace-preserving $*$-automorphisms $\alpha_g$. Assume that $g\mapsto\alpha_g(A)$ is continuous in $L_1(\mathcal M)$ for each $A\in\mathcal M$. The map
\[
    J:\mathcal M\longrightarrow L_\infty(G)\,\overline\otimes\,\mathcal M,
    \qquad (JA)(g)=\alpha_g(A),
\]
is a trace-preserving $*$-homomorphism. For $1\leq p<\infty$, it extends to an isometry from $L_p(\mathcal M)$ into $L_p(G;L_p(\mathcal M))$.

Let $P_t$ and $\nabla=(D_1,\ldots,D_m)$ satisfy the assumptions of Section~\ref{subsec:semigroupDuality} with $\Omega=G$. Suppose that $P_t$ admits the kernel representation
\[
    P_tf(g)=\int_G k_t(h)R_hf(g)\dd\mu(h).
\]
Replacing the right translations $R_h$ by the automorphisms $\alpha_h$, we define the transferred semigroup on $\mathcal M$ by
\[
    T_tA=\int_G k_t(h)\alpha_h(A)\dd\mu(h).
\]
Since $\alpha_{gh}=\alpha_g\alpha_h$, we have
\[
    [(P_t\otimes\id_{\mathcal M})JA](g)
    =\int_G k_t(h)\alpha_{gh}(A)\dd\mu(h)
    =\alpha_g(T_tA)=[J(T_tA)](g).
\]
Equivalently, the following diagram commutes.
\[
\begin{tikzcd}[column sep=large, row sep=large]
    \mathcal M \arrow[r, "T_t"] \arrow[d, "J"'] &
    \mathcal M \arrow[d, "J"] \\
    L_\infty(G)\,\overline\otimes\,\mathcal M \arrow[r, "P_t\otimes\id_{\mathcal M}"'] &
    L_\infty(G)\,\overline\otimes\,\mathcal M
\end{tikzcd}
\]

To transfer the two sides of Corollary~\ref{cor:operatorValuedL1}, let $\mathcal E_G A=\int_G\alpha_g(A)\dd\mu(g)$. By Haar invariance, $J(\mathcal E_G A)$ is the constant function $\mathbb E(JA)$. Thus
\[
    \norm*{JA-\mathbb E(JA)}_{L_1(G;L_1(\mathcal M))}
    =\norm*{J(A-\mathcal E_G A)}_{L_1(G;L_1(\mathcal M))}
    =\norm{A-\mathcal E_G A}_1.
\]

Assume further that $\nabla$ commutes with left translations. Then there exists a unique transferred gradient $\delta=(\delta_1,\ldots,\delta_m)$ on $\{A\in L_1(\mathcal M):JA\in\dom(\nabla)\}$ such that
\[
    D_j(JA)=J(\delta_j A),\qquad 1\leq j\leq m.
\]
Indeed, for fixed $h\in G$, applying $D_j$ in the variable $g$ to $(JA)(hg)=\alpha_h((JA)(g))$ and using commutation with left translations gives $(D_jJA)(hg)=\alpha_h((D_jJA)(g))$ for almost every $g\in G$. Thus $g\mapsto\alpha_{g^{-1}}((D_jJA)(g))$ is invariant under left translations and hence equal almost everywhere to a constant $\delta_j A\in L_1(\mathcal M)$. Since $J$ is a $*$-homomorphism, we obtain
\[
    \abs{\nabla(JA)}
    =\left(\sum_{j=1}^m\abs{J(\delta_j A)}^2\right)^{1/2}
    =J\left(\left(\sum_{j=1}^m\abs{\delta_j A}^2\right)^{1/2}\right).
\]

\begin{thm}\label{thm:transferredL1}
Suppose $C_2<\infty$. For $n\geq1$, let $G^n$ act on $(\mathcal M,\tau)$ and define $J$ and $\mathcal E_{G^n}$ as above. For every $A\in L_1(\mathcal M)$ with $JA\in\dom(\nabla^{(n)})$, we have
\[
    \norm{A-\mathcal E_{G^n}A}_1
    \leq C_2\norm*{\left(\sum_{i=1}^n\sum_{j=1}^m\abs{\delta_{i,j}A}^2\right)^{1/2}}_1,
\]
where $C_2$ is the coefficient for $G$.
\end{thm}
\begin{proof}
The identities above apply on $G^n$ since $\nabla^{(n)}$ commutes with left translations. Applying Corollary~\ref{cor:operatorValuedL1} to $JA$ and using the $L_1$-isometry of $J$ yields the desired inequality.
\end{proof}

\subsection{Applications to matrix algebras}\label{subsec:matrixApplications}
Let $U:G\to\mathrm U(d)$ be a continuous projective unitary representation of a compact group $G$. The conjugation action $\alpha_g(A)=U_gAU_g^*$ induces the product action $\alpha_{g_1}\otimes\cdots\otimes\alpha_{g_n}$ on $M_d^{\otimes n}$. Writing $\mathcal E=\mathcal E_G$, we have $\mathcal E_{G^n}=\mathcal E^{\otimes n}$. If $U$ is irreducible, Schur's lemma gives $\mathcal E^{\otimes n}A=d^{-n}\tr(A)I$.

For finite $G$ and $S$ as in Section~\ref{subsec:finiteGroups}, the averaging gradient $I-E$ transfers to $I-\mathcal E$. Since $D_s(JA)=J(A-\alpha_s(A))$, the normalized edge gradient transfers to $(d_{i,s})_{i,s}/\sqrt{2|S|}$, where $d_{i,s}$ acts as $I-\alpha_s$ on the $i$-th factor.

\subsubsection{Depolarizing semigroup on qubits}\label{subsec:qubitDepolarizing}
Let $S=G=\mathbb Z_2^2$ and let $\sigma_x,\sigma_y,\sigma_z$ be the Pauli matrices. The unitaries $U_{a,b}=\sigma_x^a\sigma_z^b$ form an irreducible projective representation of $G$ on $\mathbb C^2$. Averaging over $G$ gives
\[
    \mathcal E(A)=\frac14\left(A+\sigma_xA\sigma_x+
       \sigma_yA\sigma_y+\sigma_zA\sigma_z\right)
       =\frac{\tr(A)}{2}I.
\]
The classical depolarizing semigroup $P_t=e^{-t}I+(1-e^{-t})E$ transfers to the quantum depolarizing semigroup $T_t=e^{-t}I+(1-e^{-t})\mathcal E$. Write $\mathfrak D=I-\mathcal E$ and $\mathfrak D_i=I-\mathcal E_i$, where $\mathcal E_i$ acts as $\mathcal E$ on the $i$-th qubit. For the averaging gradient, Theorem~\ref{thm:transferredL1} with $C_2^{\mathrm{avg}}$ from Example~\ref{exmp:fourPointAveraging} gives the following bound.
\begin{cor}[Averaging gradient bound]
For every $A\in M_2^{\otimes n}$,
\begin{equation}\label{eq:qubitQPoincare}
    \norm{A-2^{-n}\tr(A)I}_1
       \leq\frac{2\pi}{3}\norm*{\left(\sum_{i=1}^n\abs{\mathfrak D_i A}^2\right)^{1/2}}_1.
\end{equation}
\end{cor}

\begin{cor}[Carré du champ bound]\label{cor:qubitGamma}
For every $A\in M_2^{\otimes n}$,
\[
    \norm{A-2^{-n}\tr(A)I}_1
    \leq \frac{2\sqrt{2}\pi}{3\sqrt{3}}\norm{\Gamma(A)^{1/2}}_1,
\]
where $\Gamma(A)\coloneq\frac12\sum_{i=1}^n\left[\mathfrak{D}_i(A^*)A+A^*\mathfrak{D}_i(A)-\mathfrak{D}_i(A^*A)\right]$.
\end{cor}
\begin{proof}
Expanding the squares and using the Pauli averaging formula gives
\begin{align*}
    \frac{1}{8}\sum_{s\in G}\abs{d_{i,s}A}^2
    &=\frac{1}{2}\left[A^*A-A^*\mathcal{E}_i(A)-\mathcal{E}_i(A^*)A+\mathcal{E}_i(A^*A)\right]\\
    &=\frac{1}{2}\left[A^*\mathfrak{D}_i(A)+\mathfrak{D}_i(A^*)A - \mathfrak{D}_i(A^*A)\right].
\end{align*}
Thus $\Gamma(A)=\frac18\sum_{i=1}^n\sum_{s\in G}\abs{d_{i,s}A}^2$. Theorem~\ref{thm:transferredL1} now applies with $C_2^{\mathrm{edge}}$ from Example~\ref{exmp:fourPointAveraging}.
\end{proof}

\begin{rmk}[Comparison with Chang and Li]\label{rmk:changLiComparison}
Applying semigroup duality directly to matrices, Chang and Li \cite[Proposition~2.15]{chang2026quantumtalagrandtypeinequalitiesvariance} obtained Eq.~\eqref{eq:qubitQPoincare} with the same coefficient $2\pi/3$. Their gradient comparison $\sum_i\abs{\mathfrak D_i A}^2\leq\frac32\Gamma(A)$ yields the carré du champ coefficient $\pi\sqrt{2/3}$ \cite[Lemma~2.9 and Remark~2.16]{chang2026quantumtalagrandtypeinequalitiesvariance}, which is $3/2$ times the coefficient in Corollary~\ref{cor:qubitGamma}.

In Corollary~\ref{cor:qubitGamma}, we identify $\Gamma(A)$ with the squared modulus of the transferred edge gradient. The bound is then obtained by transferring the $L_1$-Poincaré inequality for the normalized edge gradient on the Klein four-group. For $\alpha=1/2$ and $q=\infty$, Chang and Li \cite[Proposition~2.13]{chang2026quantumtalagrandtypeinequalitiesvariance} obtained the same time-dependent bound $C_{2,t}^{\mathrm{edge}}=\sqrt{2/((e^t-1)(e^t+3))}$, which integrates to the constant in Corollary~\ref{cor:qubitGamma}.
\end{rmk}

\begin{exmp}[Continuous realization of depolarization]\label{rmk:su2QubitTransfer}
For the natural representation $U_g=g$ of $\mathrm{SU}(2)$, the operator $L/8$ from Example~\ref{exmp:SU2} transfers to the qubit depolarizing generator $\mathfrak D A=\nobreak\frac18\sum_p[\sigma_p,[\sigma_p,A]]$ \cite[Theorem~II.3]{bardet2021group}. For the product action of $\mathrm{SU}(2)^n$, the transferred gradient has components $-i[\sigma_p^{(i)},A]/\sqrt8$, where $\sigma_p^{(i)}$ acts on the $i$-th qubit. Since $[\sigma_p,A]=\sigma_p(A-\sigma_p A\sigma_p)$, we obtain the same carré du champ as for the Klein four-group,
\[
    \frac18\sum_{i=1}^n\sum_{p=x,y,z}|[\sigma_p^{(i)},A]|^2
    =\frac18\sum_{i=1}^n\sum_p
       |A-\sigma_p^{(i)}A\sigma_p^{(i)}|^2
    =\Gamma(A).
\]

By scaling, we obtain the carré du champ coefficient $\sqrt8\,C_2(\mathrm{SU}(2))$. The lower bound in Example~\ref{exmp:SU2} shows that transference from $\mathrm{SU}(2)$ yields a coefficient at least $3/2$ times that obtained from the Klein four-group in Corollary~\ref{cor:qubitGamma}.
\end{exmp}

\subsubsection{Two Pauli directions on qubits}\label{subsec:qubitHorizontal}
On the Klein four-group $G=\mathbb Z_2^2$, take $S=\{(1,0),(0,1)\}$ and $U_{a,b}=\sigma_x^a\sigma_y^b$. The semigroups $e^{-tL_S}$ on $G$ and $e^{-tL_{\mathcal H}/4}$ on $\mathrm{SU}(2)$ transfer to the same qubit semigroup $T_t$ \cite[Remark~II.5]{bardet2021group}. Its generator is
\[
    A\longmapsto\frac12(2A-\sigma_xA\sigma_x-\sigma_yA\sigma_y)
    =\frac14\sum_{p\in\{x,y\}}[\sigma_p,[\sigma_p,A]].
\]
In the Pauli basis $(I,\sigma_x,\sigma_y,\sigma_z)$, $T_t$ is diagonal with entries $1,e^{-t},e^{-t},e^{-2t}$. Thus $T_tA\to\tr(A)I/2$ as $t\to\infty$. As in Example~\ref{rmk:su2QubitTransfer}, the two product actions give the same carré du champ on $M_2^{\otimes n}$,
\[
    \Gamma_{\mathcal H}(A)
       =\frac14\sum_{i=1}^n\sum_{p\in\{x,y\}}
          |A-\sigma_p^{(i)}A\sigma_p^{(i)}|^2.
\]

Each component of the normalized edge gradient satisfies $(I-R_s)/2=I-(I+R_s)/2$, where $(I+R_s)/2$ averages over the corresponding coordinate of $G$. Thus $\nabla_S$ is the product gradient associated with $I-E$ on $\mathbb Z_2$. By Theorem~\ref{thm:abstractTensorL1} and Example~\ref{exmp:fourPointAveraging} with $N=2$, we obtain $C_2(G,S)=\pi/2$. Applying Theorem~\ref{thm:transferredL1}, we obtain, for every $A\in M_2^{\otimes n}$,
\begin{equation}\label{eq:horizontalPauliPoincare}
    \norm{A-2^{-n}\tr(A)I}_1
    \leq\frac\pi2\norm{\Gamma_{\mathcal H}(A)^{1/2}}_1.
\end{equation}
For $\mathrm{SU}(2)$, the corresponding coefficient is $2C_2^{\mathcal H}$ by scaling, where $C_2^\mathcal{H}$ is as in Example~\ref{exmp:SU2}. This is at least $\sqrt2$ times the coefficient in Eq.~\eqref{eq:horizontalPauliPoincare}.

The maximally mixed state is the unique state invariant under conjugation by $\sigma_x^{(i)}$ and $\sigma_y^{(i)}$ for every $i$. Eq.~\eqref{eq:horizontalPauliPoincare} gives a dimension-free quantitative version of this fact. Moreover, with weight $1/8$ on each squared difference, removing the $z$-direction replaces $\Gamma(A)$ by $\Gamma_{\mathcal H}(A)/2\leq\Gamma(A)$. Under this normalization, the coefficients obtained in Corollary~\ref{cor:qubitGamma} and Eq.~\eqref{eq:horizontalPauliPoincare} are $2\sqrt{2}\pi/(3\sqrt{3})$ and $\pi/\sqrt{2}$, respectively. The latter is still half the carré du champ coefficient in \cite[Theorem~6.14]{rouze2024quantum}.

\subsubsection{Dephasing semigroup}\label{subsec:dephasing}
For $m\geq2$, take $S=G=\mathbb Z_m$ and consider the unitary representation $U_r=V^r$, where $V=\operatorname{diag}(e^{2\pi ij/m})_{j=0}^{m-1}$. By discrete Fourier orthogonality, averaging over $G$ gives the diagonal expectation
\[
    \mathcal E_{\mathrm{diag}}(A)
       =\frac1m\sum_{r=0}^{m-1}V^rAV^{-r}
       =\operatorname{diag}(A_{00},\ldots,A_{m-1,m-1}).
\]
The classical depolarizing semigroup transfers to the dephasing semigroup $T_tA=e^{-t}A+(1-e^{-t})\mathcal E_{\mathrm{diag}}(A)$ \cite[Section~IV-B(a)]{bardet2021group}.

On $M_m^{\otimes n}$, the squared modulus of the transferred edge gradient is
\[
    \Gamma_{\mathrm{diag}}^{(n)}(A)
       =\frac1{2m}\sum_{i=1}^n\sum_{r=0}^{m-1}
          |A-V_i^rAV_i^{-r}|^2,
\]
where $V_i$ acts on the $i$-th factor. Theorem~\ref{thm:transferredL1} and Example~\ref{exmp:fourPointAveraging} with $N=m$ give, for every $A\in M_m^{\otimes n}$,
\[
    \norm{A-\mathcal E_{\mathrm{diag}}^{\otimes n}A}_1
    \leq\sqrt{\frac{2m}{m-1}}\arctan\sqrt{m-1}\,
       \norm{\Gamma_{\mathrm{diag}}^{(n)}(A)^{1/2}}_1.
\]
The coefficient is bounded by $\pi/\sqrt2$ uniformly in $m$.

\subsection{Noncommutative tori}\label{subsec:noncommutativeTori}
On the classical torus $\mathbb T^d=(\mathbb R/2\pi\mathbb Z)^d$, consider the coordinate derivatives $D_j=\partial/\partial x_j$ and the heat semigroup $P_t=e^{-tL}$, where $L=-\sum_{j=1}^d D_j^2$. For the characters $\chi_k(x)=e^{ik\cdot x}$, $k\in\mathbb Z^d$, we have
\[
    P_t\chi_k=e^{-t|k|^2}\chi_k,\qquad
    D_j\chi_k=ik_j\chi_k,\quad 1\leq j\leq d.
\]

Let $\theta$ be a real skew-symmetric $d\times d$ matrix. The noncommutative torus is generated by unitaries $U_1,\ldots,U_d$ satisfying
\[
    U_jU_k=e^{2\pi i\theta_{jk}}U_kU_j.
\]
Writing $U^k=U_1^{k_1}\cdots U_d^{k_d}$ for $k\in\mathbb Z^d$, we have $\mathcal M=L_\infty(\mathbb T_\theta^d)=\overline{\operatorname{span}\{U^k:k\in\mathbb Z^d\}}^{\,w^*}$. Equip $\mathcal M$ with the normal faithful finite trace $\tau$ determined by $\tau(U^k)=\bm1_{\{k=0\}}$.

Following Chen, Xu and Yin \cite[Section~2.3]{chen2013harmonic}, we consider the trace-preserving action of $\mathbb T^d$ on $\mathcal M$ given by $\alpha_x(U^k)=\chi_k(x)U^k$. For a polynomial $A=\sum_k a_kU^k$, averaging over $\mathbb T^d$ gives $\mathcal E_{\mathbb T^d}A=a_0I=\tau(A)I$. Under this action, $P_t$ and $D_j$ transfer to the heat semigroup $T_t$ and the partial derivatives $\delta_j$ on $\mathcal M$ given by
\[
    T_t(U^k)=e^{-t|k|^2}U^k,\qquad
    \delta_j(U^k)=ik_jU^k,\quad 1\leq j\leq d.
\]
Applying Theorem~\ref{thm:transferredL1} with $G=\mathbb T$ and $n=d$, we obtain the following corollary.

\begin{cor}[$L_1$-Poincaré inequality on noncommutative tori]\label{cor:torusPoincare}
For $A\in L_1(\mathcal M)$ in the domain of $\delta$,
\[
    \norm{A-\tau(A)I}_1
    \leq C_2(\mathbb T)\norm*{\left(\sum_{j=1}^d\abs{\delta_j A}^2\right)^{1/2}}_1.
\]
The coefficient $C_2(\mathbb T)$ from Example~\ref{exmp:flatTori} is independent of both $d$ and $\theta$.
\end{cor}

For a related Poincaré inequality on quantum tori, see \cite[Theorem~2.12]{xiong2018sobolev}.

\bibliographystyle{abbrv}
\bibliography{dimensionsfree}

\end{document}